\documentclass[11pt]{amsart}
\usepackage[T1]{fontenc}
\usepackage{lmodern}
\usepackage[margin=1.07in]{geometry}
\usepackage{amsmath,amssymb,amsthm,mathtools,microtype}
\usepackage[final,hidelinks]{hyperref}
\usepackage[capitalise,nameinlink,noabbrev]{cleveref}

\allowdisplaybreaks[2]

\newcommand{\R}{\mathbb R}
\newcommand{\C}{\mathbb C}
\newcommand{\Z}{\mathbb Z}
\newcommand{\PP}{\mathbb P}
\newcommand{\Sph}{\mathbb S}
\newcommand{\Hom}{\operatorname{Hom}}
\newcommand{\ev}{\operatorname{ev}}
\newcommand{\rank}{\operatorname{rank}}
\newcommand{\tr}{\operatorname{tr}}
\newcommand{\Span}{\operatorname{span}}
\newcommand{\CB}{\operatorname{CB}}
\newcommand{\Ecal}{\mathcal E}
\newcommand{\diag}{\operatorname{diag}}

\newtheorem{theorem}{Theorem}[section]
\newtheorem{proposition}[theorem]{Proposition}
\newtheorem{lemma}[theorem]{Lemma}
\newtheorem{corollary}[theorem]{Corollary}
\theoremstyle{definition}
\newtheorem{definition}[theorem]{Definition}
\theoremstyle{remark}
\newtheorem{remark}[theorem]{Remark}

\numberwithin{equation}{section}

\title[Classification of 24-point spherical $5$-designs on $\Sph^3$]{Classification of 24-point spherical $5$-designs on $\Sph^3$}
\author{Zhuo Cheng}
\address{School of Mathematics and Statistics, HNP-LAMA, Central South
  University, Changsha, Hunan 410083, P. R. China}
\email{zhuo@outlook.cz}

\author{Deyu Yu}
\address{School of Mathematics and Statistics, HNP-LAMA, Central South
  University, Changsha, Hunan 410083, P. R. China}
\email{242107002@csu.edu.cn}
\date{November 2026}

\begin{document}

\begin{abstract}
We prove that every spherical $5$-design on $\Sph^3$ has
at least $24$ points and give a complete classification
of the extremal configurations. Up to orthogonal
transformation, every $24$-point spherical $5$-design
is the union of four regular hexagons lying in the Hopf
fibres over the vertices of a regular tetrahedron in $\Sph^2$. As a consequence, no $24$-point spherical code on $\Sph^3$ is universally optimal, proving a conjecture of Cohn, Conway, Elkies, and Kumar \cite{CohnConwayElkiesKumar2007}. 
\end{abstract}

\maketitle

\section{Introduction}\label{sec:introduction}

A finite nonempty subset $X\subset\Sph^{d-1}$ is a \emph{spherical $t$-design}
if, for every polynomial $P$ in $d$ variables of total degree at most $t$,
\begin{equation}\label{eq:definition}
 \frac{1}{|X|}\sum_{x\in X}P(x)
 =\int_{\Sph^{d-1}}P(x)\,d\sigma(x),
\end{equation}
where $\sigma$ denotes the normalized surface measure on $\Sph^{d-1}$.
Spherical designs were introduced by Delsarte, Goethals, and Seidel
\cite{DelsarteGoethalsSeidel1977} in their study of spherical codes.
Write $N_t(\Sph^{d-1})$ for the minimum cardinality of a spherical $t$-design on
$\Sph^{d-1}$. The existence of spherical designs of arbitrary strength and dimension
was established by Seymour and Zaslavsky \cite{SeymourZaslavsky1984}.
For odd degree $2m+1$,
M\"oller's lower bound~\cite{Moller} states that
\[
 N\ge 2D,\qquad
 D=\dim H_m=\binom{m+d-1}{d-1},
\]
where $H_m$ is the space of restrictions to $\mathbb{S}^{d-1}$ of
homogeneous polynomials of degree $m$.
Designs attaining the bound are called \emph{tight}.
Tight designs of odd strength are antipodal, and the results of Bannai and
Damerell \cite{BannaiDamerell1979,BannaiDamerell1980} place severe restrictions
on their existence. For fixed $d$, Bondarenko, Radchenko, and Viazovska
\cite{BondarenkoRadchenkoViazovska2013} proved the upper bound of order $t^{d-1}$
conjectured by Korevaar and Meyers \cite{KorevaarMeyers1993}.
The exact minimum, however, is known in relatively few cases.

In this paper we are concerned primarily with spherical $5$-designs on $\Sph^3$.
The vertices of the regular $24$-cell, or equivalently the normalized roots of
$D_4$, form a spherical $5$-design. The lower bound in this case is $20$,
but there is no tight spherical $5$-design on $\Sph^3$
\cite{DelsarteGoethalsSeidel1977,Reznick1995}.
Numerical investigations by Sloane, Hardin, and Cara \cite{SloaneHardinCara2003}
suggested that the $24$-cell has the smallest possible cardinality.
Bondarenko, Radchenko, and Viazovska \cite{BondarenkoRadchenkoViazovska2013}
recorded the bounds $22\le N_5(\Sph^3)\le24$ and noted the conjecture
that the $24$-cell attains the minimum. We prove that the minimum is $24$.

The classification of $24$-point designs is a separate question, since the
$24$-cell is not isolated among spherical $5$-designs. Cohn, Conway, Elkies,
and Kumar \cite[\S4]{CohnConwayElkiesKumar2007}, using a construction of Sali
\cite{Sali1994}, obtained a three-parameter family of spherical $5$-designs
by rotating four regular hexagons in the $24$-cell independently. They
conjectured that every $24$-point spherical $5$-design on $\Sph^3$ is
orthogonally equivalent to a member of this family. We describe the family
using the Hopf map.

\begin{definition}\label{def:hopf}
The \emph{Hopf map} $\pi:\Sph^3\to\Sph^2$ is defined by
\begin{equation}\label{eq:hopf-map}
 \pi(z,w)=(2z\overline w,|z|^2-|w|^2).
\end{equation}
For $a\in\Sph^3$, the \emph{Hopf fibre} through $a$ is
\[
 \pi^{-1}(\pi(a))=\{\lambda a:\lambda\in\Sph^1\},
\]
where $\Sph^1=\{\lambda\in\C:|\lambda|=1\}$.
Each Hopf fibre is a great circle in $\Sph^3$, namely the intersection
of $\Sph^3$ with the real plane $\Span_{\R}\{a,ia\}$.
\end{definition}

For related constructions of spherical designs using projective and Hopf
maps, we refer to \cite{Okuda2015,Lindblad2026}.
Let $\omega=e^{2\pi i/3}$ and $\mu_6=\{\zeta\in\C:\zeta^6=1\}$. Set
\begin{equation}\label{eq:base-lines}
 a_0=(1,0),\qquad
 a_{j+1}=\left(\frac{1}{\sqrt{3}},\sqrt{\frac{2}{3}}\,\omega^j\right),
 \quad j=0,1,2.
\end{equation}
The Hopf images of these four points are
\[
 \pi(a_0)=(0,1),\qquad
 \pi(a_{j+1})=\left(\frac{2\sqrt{2}}{3}\,\omega^{-j},-\frac13\right),
 \quad j=0,1,2.
\]
Their pairwise inner products are $-1/3$, so they are the vertices of
a regular tetrahedron on $\Sph^2$.
For $\lambda_0,\ldots,\lambda_3\in\Sph^1$, define
\begin{equation}\label{eq:family}
 \mathcal X(\lambda_0,\ldots,\lambda_3)
 =\bigcup_{j=0}^{3}\{\lambda_j\zeta a_j:\zeta\in\mu_6\}.
\end{equation}
Each set $\lambda_j\mu_6 a_j$ is a regular hexagon in the Hopf fibre
over $\pi(a_j)$, and its phase $\lambda_j$ determines its rotation within
that fibre. Multiplication by $\overline{\lambda_0}$ is an orthogonal
transformation of $\R^4$ and sends $\mathcal X(\lambda_0,\ldots,\lambda_3)$
to $\mathcal X(1,\overline{\lambda_0}\lambda_1,\overline{\lambda_0}\lambda_2,
\overline{\lambda_0}\lambda_3)$. Thus the family is described, up to
orthogonal equivalence, by three relative phases. This parametrization
need not be injective, since replacing any phase by its product with an
element of $\mu_6$ leaves the point set unchanged.
Our first theorem proves the classification conjecture of Cohn, Conway,
Elkies, and Kumar.

\begin{theorem}\label{thm:classification}
A set $X\subset\Sph^3$ of cardinality $24$ is a spherical $5$-design if and
only if there exist $T\in O(4)$ and $\lambda_1,\lambda_2,\lambda_3\in\Sph^1$
such that
\[
 T(X)=\mathcal X(1,\lambda_1,\lambda_2,\lambda_3).
\]
Equivalently, up to an orthogonal transformation, $X$ is the union of four
regular hexagons in the Hopf fibres over the vertices of a regular
tetrahedron on $\Sph^2$.
\end{theorem}

The first step in the classification is to prove that every such design is
antipodal. Odd-degree exactness alone does not imply antipodality. We show
that every odd-strength design with cardinality sufficiently close to
M\"oller's lower bound is antipodal.

\begin{theorem}\label{thm:near-tight}
Let $d\ge2$ and $s\ge1$, and let $X\subset\Sph^{d-1}$ be a spherical $(2s+1)$-design
of cardinality $N$. Set
\[
 D=\binom{d+s-1}{s},\qquad N=2D+e.
\]
If $e\le s+1$ and $(s+1)e<D$, then $X=-X$.
\end{theorem}

If $d\ge4$ and $s\ge2$, the second inequality is automatic whenever $e\le s+1$.
In particular, a spherical $5$-design on $\Sph^{d-1}$ with at most $d(d+1)+3$
points is antipodal for $d\ge4$. Combining it with Reznick's nonexistence theorem
for spherical $5$-designs with $\binom{d+1}{2}+1$ antipodal pairs
\cite{Reznick1995}, it excludes spherical $5$-designs on $\Sph^3$ with
$21$, $22$, or $23$ points.
We also give direct proofs of the nonexistence of
$20$- and $22$-point designs.

\begin{theorem}\label{thm:N5S3}
Every spherical $5$-design on $\Sph^3$ has at least $24$ points, and this
bound is attained.
\end{theorem}

One application of \cref{thm:classification} concerns the universal optimality
of spherical codes, as introduced by Cohn and Kumar \cite{CohnKumar2007}.
For a finite set $Y\subset\Sph^{d-1}$ and a function $f:[-1,1)\to\R$, put
\[
 E_f(Y)=\sum_{\substack{x,y\in Y\\x\ne y}}f(x\cdot y).
\]
A smooth function $f$ on $[-1,1)$ is \emph{absolutely monotonic} if
$f^{(k)}\ge0$ for every $k\ge0$. The set $Y$ is \emph{universally optimal}
if it minimizes $E_f$ among all subsets of $\Sph^{d-1}$ of the same cardinality
for every absolutely monotonic $f$.
Cohn and Kumar proved the universal optimality of many spherical configurations,
including the $E_8$ roots and the vertices of the regular $600$-cell.
For the $D_4$ root system, the situation is different. Cohn, Conway, Elkies,
and Kumar \cite[\S3]{CohnConwayElkiesKumar2007} exhibited a configuration of
$24$ points with strictly smaller energy than the $24$-cell for the potential
$f(t)=(1+t)^8$. They also conjectured that no other configuration of $24$ points
on $\Sph^3$ is universally optimal.

Any universally optimal $24$-point code on $\Sph^3$ must be a spherical $5$-design,
since the minimum of $E_f$ for $f(t)=(1+t)^5$ is attained precisely by these designs.
On the other hand, the $24$-cell is, up to orthogonal equivalence, the unique
minimizer of $E_f$ for $f(t)=(1+t)^8$ within the family \eqref{eq:family}
\cite[\S5]{CohnConwayElkiesKumar2007}. In view of \cref{thm:classification},
a universally optimal configuration would therefore have to be the $24$-cell
itself, which is not universally optimal. This proves the second conjecture of
Cohn, Conway, Elkies, and Kumar.

\begin{corollary}\label{cor:no-universal}
There is no universally optimal spherical code of $24$ points on $\Sph^3$.
\end{corollary}

The paper is organized as follows. In \cref{sec:framework} we introduce polynomial evaluation
spaces and recall two inequalities for the Hilbert functions of finite projective
sets. In \cref{sec:antipodality} we apply these inequalities to prove \cref{thm:near-tight}.
In \cref{sec:degree-five} we prove \cref{thm:N5S3} and show that a $24$-point spherical $5$-design on $\Sph^3$ is also antipodal.
Finally, in \cref{sec:classification-proof} we complete the
classification conjecture and the proof of \cref{cor:no-universal}.

\section{Preliminaries}
\label{sec:framework}

\subsection{Homogeneous polynomials and evaluation matrices}

Let $\Hom_j(\R^d)$ denote the space of real homogeneous
polynomials of degree $j$ in $d$ variables, and let $\Ecal_j$
denote the space of their restrictions to $\Sph^{d-1}$.
By homogeneity, $p(rx)=r^jp(x)$ for $r>0$, so any member
of $\Hom_j(\R^d)$ vanishing on $\Sph^{d-1}$ vanishes
identically on $\R^d$. Restriction to $\Sph^{d-1}$ is
therefore injective, and
\[
 D_j:=\dim\Ecal_j=\dim\Hom_j(\R^d)
 =\binom{d+j-1}{j}.
\]
In particular, $D_2=10$ and $D_3=20$ on $\Sph^3$.

Equip $\Ecal_j$ with the inner product
\[
 \langle p,q\rangle
 =\int_{\Sph^{d-1}}p(x)q(x)\,d\sigma(x).
\]
Given an orthonormal basis $\phi_1,\ldots,\phi_{D_j}$
of $\Ecal_j$, the reproducing kernel
\[
 K_j(x,y)=\sum_{\ell=1}^{D_j}\phi_\ell(x)\phi_\ell(y)
\]
is independent of the choice of basis and satisfies
\[
 p(x)=\int_{\Sph^{d-1}}K_j(x,y)p(y)\,d\sigma(y)
\]
for every $p\in\Ecal_j$.

By orthogonal invariance, $K_j(x,y)$ depends only on
the inner product $x\cdot y$. In particular, $K_j(x,x)$
is constant on $\Sph^{d-1}$, and
\[
 K_j(x,x)
 =\int_{\Sph^{d-1}}K_j(y,y)\,d\sigma(y)
 =D_j.
\]
We therefore write $K_j(x,y)=K_j(x\cdot y)$,
with $K_j(1)=D_j$.

\begin{definition}
\label{def:evaluation-matrix}
Let $Y=\{y_1,\ldots,y_m\}\subset\Sph^{d-1}$ be a finite
set, and let $\phi_1,\ldots,\phi_{D_j}$ be an orthonormal
basis of $\Ecal_j$. The degree-$j$ evaluation map on $Y$
is defined by
\[
 \ev_{Y,j}:\Ecal_j\longrightarrow\R^m,
 \qquad
 p\longmapsto
 \bigl(p(y_1),\ldots,p(y_m)\bigr).
\]
The \emph{evaluation matrix} is
\[
 A_{Y,j}=
 \bigl(\phi_\ell(y_r)\bigr)_{
  1\le r\le m,\;1\le\ell\le D_j}.
\]
We denote the image of $\ev_{Y,j}$ by
\[
 E_j(Y):=\ev_{Y,j}(\Ecal_j)\subset\R^Y.
\]
\end{definition}

By definition,
\[
 \dim E_j(Y)=\rank A_{Y,j}.
\]
The row Gram matrix of $A_{Y,j}$ is given by
\begin{equation}\label{eq:evaluation-kernel}
 A_{Y,j}A_{Y,j}^{\mathsf T}
 =\bigl(K_j(y_r\cdot y_s)\bigr)_{r,s=1}^m.
\end{equation}
Since $K_j(1)=D_j$, each row of $A_{Y,j}$ has squared
Euclidean norm $D_j$. Consequently,
\begin{equation}\label{eq:evaluation-trace}
 \tr(A_{Y,j}^{\mathsf T}A_{Y,j})=mD_j.
\end{equation}

If $X\subset\Sph^{d-1}$ is a spherical $t$-design
and $2j\le t$, then products of elements of $\Ecal_j$
are integrated exactly on $X$. Orthonormality of
$\phi_1,\ldots,\phi_{D_j}$ gives
\[
 \frac{1}{|X|}
 \sum_{x\in X}\phi_k(x)\phi_\ell(x)
 =
 \int_{\Sph^{d-1}}
 \phi_k(x)\phi_\ell(x)\,d\sigma(x)
 =\delta_{k\ell}.
\]
Equivalently,
\begin{equation}\label{eq:frame-identity}
 A_{X,j}^{\mathsf T}A_{X,j}=|X|I_{D_j},
\end{equation}
so the rows of $A_{X,j}$ form an equal-norm tight
frame for $\R^{D_j}$.

\subsection{From spherical sets to projective point sets}

Write $[y]$ for the complex line spanned by a nonzero
vector $y\in\C^d$, viewed as a point of complex projective
space $\PP^{d-1}_{\C}$. Since a homogeneous polynomial
$F$ of degree $j$ satisfies
\[
 F(\lambda y)=\lambda^jF(y),
 \qquad \lambda\in\C^\times,
\]
its vanishing at $y$ depends only on $[y]$.

For a finite set $Y\subset\Sph^{d-1}$ containing no
antipodal pair, define its projective image by
\[
 Z_Y=\{[y]:y\in Y\}\subset\PP^{d-1}_{\C}.
\]
Since two real unit vectors span the same complex line
if and only if they coincide up to sign, we have
$|Z_Y|=|Y|$. Passing to $\C$ does not change the rank
of the evaluation matrix.

Let
\[
 S=\C[x_1,\ldots,x_d]=\bigoplus_{j\ge0}S_j,
 \qquad S_j=\Hom_j(\C^d).
\]
The homogeneous vanishing ideal of a finite set
$Z\subset\PP^{d-1}_{\C}$ is
\[
 I(Z)=\bigoplus_{j\ge0}I(Z)_j,
\]
where
\[
 I(Z)_j=
 \{F\in S_j:F(P)=0\text{ for all }P\in Z\}.
\]
The quotient $R=S/I(Z)$ is the homogeneous coordinate
ring of $Z$.

\begin{definition}
\label{def:hilbert-function}
Let $Z\subset\PP^{d-1}_{\C}$ be a finite set with
homogeneous vanishing ideal $I(Z)$. The
\emph{Hilbert function} of $Z$ is defined, for $j\ge0$, by
\begin{equation}\label{eq:Hilbert-definition}
 h_Z(j)=\dim_\C R_j
       =\dim_\C S_j-\dim_\C I(Z)_j.
\end{equation}
Set $h_Z(-1)=0$. The first difference of the Hilbert
function is defined by
\begin{equation}\label{eq:Hilbert-difference}
 \delta_j(Z)=h_Z(j)-h_Z(j-1).
\end{equation}
\end{definition}

Equivalently, $h_Z(j)$ is the rank of the evaluation
map of $S_j$ at homogeneous representatives of the
points of $Z$. Changing the representatives rescales
the rows of the evaluation matrix by nonzero scalars
and hence preserves its rank.

When $Z=Z_Y$ for a set $Y\subset\Sph^{d-1}$ containing
no antipodal pair, we write
\[
 h_Y(j):=h_{Z_Y}(j),
 \qquad
 \delta_j(Y):=\delta_j(Z_Y).
\]
It follows from \cref{def:evaluation-matrix,def:hilbert-function}
that
\[
 h_Y(j)=\rank A_{Y,j}=\dim E_j(Y).
\]
Thus $h_Y(j)$ is the dimension of the space of functions
on $Y$ obtained by restricting degree-$j$ homogeneous
polynomials. In particular,
\[
 h_Y(1)=\dim\Span_{\R}(Y).
\]

For every finite set $Z$, one has
\[
 \delta_j(Z)\ge0,
 \qquad
 h_Z(j)=|Z|\quad\text{for all sufficiently large }j.
\]
Indeed, for each $P\in Z$, the product over
$Q\in Z\setminus\{P\}$ of linear forms vanishing at $Q$
but not at $P$ separates $P$ from the remaining points.
Thus evaluation is surjective for all $j\ge |Z|-1$.

To interpret $\delta_j(Z)$ algebraically, choose a linear
form $L\in S_1$ vanishing at no point of $Z$.
Multiplication by $L$ on $R$ is injective, since
$LF\in I(Z)$ implies $F\in I(Z)$.

From the short exact sequence of graded $S$-modules
\[
 0\longrightarrow R(-1)
 \xrightarrow{\,\cdot L\,}R
 \longrightarrow R/(L)
 \longrightarrow0,
\]
where $R(-1)_j=R_{j-1}$, we obtain
\begin{equation}\label{eq:hyperplane-difference}
 \delta_j(Z)=\dim_\C\bigl(R/(L)\bigr)_j.
\end{equation}
Thus $\delta_j(Z)$ is the Hilbert function of the
Artinian reduction $R/(L)$. In particular,
\[
 \delta_j(Z)\ge0,
 \qquad
 \sum_{j\ge0}\delta_j(Z)=|Z|.
\]

\subsection{Two inequalities for Hilbert functions}

\begin{definition}[Cayley--Bacharach property]
\label{def:CB}
Let $Z\subset\PP^{d-1}_{\C}$ be a finite set and let
$q\ge0$ be an integer. Following
\cite{GeramitaKreuzerRobbiano1993}, we say that $Z$
satisfies the \emph{Cayley--Bacharach property in degree $q$},
denoted by $\CB(q)$, if for every $P\in Z$ and every
$F\in S_q$,
\[
 F|_{Z\setminus\{P\}}=0
 \quad\Longrightarrow\quad F(P)=0.
\]
\end{definition}

Equivalently, no point $P\in Z$ can be separated from
$Z\setminus\{P\}$ by a hypersurface of degree $q$.
For example, any four distinct points in $\PP^1_{\C}$
satisfy $\CB(2)$, since a nonzero binary quadratic
cannot vanish at three distinct projective points.

We will use the following two inequalities for the
first differences of the Hilbert function.

\begin{lemma}\label{lem:CB-Hilbert}
Let $Z\subset\PP^{d-1}_{\C}$ be a finite set, and put
$\delta_j=h_Z(j)-h_Z(j-1)$.
\begin{enumerate}
\item[\textup{(i)}]
If $Z$ satisfies $\CB(q)$, then for every integer
$r$ with $0\le r\le q+1$,
\begin{equation}\label{eq:CB-general}
 \sum_{j=0}^{r}\delta_j
 \le
 \sum_{j=q+1-r}^{q+1}\delta_j.
\end{equation}

\item[\textup{(ii)}]
For every integer $j\ge1$ satisfying $\delta_j\le j$,
\begin{equation}\label{eq:Hilbert-growth}
 \delta_{j+1}\le\delta_j.
\end{equation}
\end{enumerate}
\end{lemma}

\begin{proof}
Part~(i) follows from the Cayley--Bacharach inequality;
see \cite{GeramitaKreuzerRobbiano1993} and
\cite[Theorem~4.9]{AngeliniChiantiniVannieuwenhoven2018}.

For part~(ii), let $A=R/(L)$ be an Artinian reduction
as in \eqref{eq:hyperplane-difference}, so that
$\delta_j=\dim_\C A_j$.
Macaulay's theorem gives
\[
 \dim_\C A_{j+1}
 \le
 (\dim_\C A_j)^{\langle j\rangle}.
\]
If $\delta_j=0$, then $A_j=0$ and hence $A_{j+1}=0$.
If $1\le c=\delta_j\le j$, the $j$-binomial expansion
of $c$ is
\[
 c=\binom{j}{j}
   +\binom{j-1}{j-1}
   +\cdots+
   \binom{j-c+1}{j-c+1}.
\]
Applying the Macaulay growth operator yields
\[
 c^{\langle j\rangle}
 =\binom{j+1}{j+1}
  +\binom{j}{j}
  +\cdots+
  \binom{j-c+2}{j-c+2}
 =c.
\]
Therefore $\delta_{j+1}\le c=\delta_j$;
see also
\cite[Proposition~2.13]{AngeliniChiantiniVannieuwenhoven2018}.
\end{proof}

In particular, if $Z$ satisfies $\CB(5)$, taking
$q=5$ and $r=2$ in \eqref{eq:CB-general} gives
\[
 h_Z(2)\le\delta_4+\delta_5+\delta_6.
\]
If $c=\delta_3\le3$, repeated application of
\eqref{eq:Hilbert-growth} gives
\[
 \delta_4,\delta_5,\delta_6\le c.
\]
Consequently,
\[
 h_Z(2)\le3c.
\]

Finally, a \emph{base point} of a linear subspace
$V\subset S_j$ is a common projective zero of all forms
in $V$. We say that $V$ is \emph{base-point-free}
on a projective subvariety if its elements have no
common zero there. In \cref{lem:hilbert-22}, we restrict
vanishing cubics successively to a general plane and
a general line, and apply
\eqref{eq:hyperplane-difference}
to estimate the Hilbert function of $Z$.

\section{Antipodality near M\"oller's lower bound}\label{sec:antipodality}

We show that spherical designs with cardinalities close to
the lower bound necessarily have an antipodal structure.

\begin{proof}[Proof of \cref{thm:near-tight}]\label{proof:near-tight}
Let $V=\{x\in X:-x\in X\}$ be the union of all complete antipodal pairs in $X$, and set
\[
 U=X\setminus V,
 \qquad m=|U|.
\]
By construction, $U$ contains no antipodal pair. Suppose toward a contradiction that $m>0$, and define
\[
 a=h_U(s),
 \qquad
 c=h_U(s+1)-h_U(s).
\]

Fix an orthonormal basis of $\Ecal_s$. Since $X$ is a spherical $(2s+1)$-design and $2s<2s+1$, \eqref{eq:frame-identity} gives
\[
 A_{X,s}^{\mathsf T}A_{X,s}=NI_D.
\]
Each row of $A_{X,s}$ has squared Euclidean norm $D$. Because $A_{U,s}^{\mathsf T}A_{U,s}$ is positive semidefinite of rank $a$, has trace $Dm$ by \eqref{eq:evaluation-trace}, and satisfies $A_{U,s}^{\mathsf T}A_{U,s}\preceq A_{X,s}^{\mathsf T}A_{X,s}=NI_D$, we obtain
\begin{equation}\label{eq:rank-trace}
 Dm\le Na.
\end{equation}

Next, for $p\in\Ecal_s$ and $q\in\Ecal_{s+1}$, the product $pq$ is homogeneous of odd degree $2s+1$. Its integral over $\Sph^{d-1}$ vanishes, so its sum over $X$ vanishes by the design property; moreover, the contributions from every antipodal pair in $V$ cancel. Consequently,
\[
 \sum_{u\in U}p(u)q(u)=0,
\]
meaning that $E_s(U)$ and $E_{s+1}(U)$ are orthogonal subspaces of $\R^U$. Comparing dimensions yields
\begin{equation}\label{eq:orthogonal-ranks}
 2a+c=h_U(s)+h_U(s+1)\le m.
\end{equation}
Combining \eqref{eq:rank-trace} and \eqref{eq:orthogonal-ranks} with $N=2D+e$ and $a\le D$ gives
\begin{equation}\label{eq:c-bound}
 c\le \frac{e}{D}a\le e.
\end{equation}

Furthermore, every homogeneous form $F\in\Hom_{2s+1}(\C^d)$ satisfies $\sum_{u\in U}F(u)=0$, again because $\sum_{x\in X}F(x)=0$ and antipodal pairs in $V$ cancel in odd degree. If such a form vanishes at all but one point of $Z_U$, this sum identity forces it to vanish at the remaining point as well. Hence $Z_U$ satisfies $\CB(2s+1)$.

Since $a=h_U(s)=\sum_{j=0}^s\delta_j(U)$, applying \cref{lem:CB-Hilbert}(i) to $Z_U$ with $q=2s+1$ and $r=s$ gives
\begin{equation}\label{eq:CB-tail}
 a\le \delta_{s+2}(U)+\delta_{s+3}(U)+\cdots+\delta_{2s+2}(U).
\end{equation}
By \eqref{eq:c-bound} and hypothesis, $\delta_{s+1}(U)=c\le e\le s+1$. Iterating \cref{lem:CB-Hilbert}(ii) from degree $s+1$ upward therefore gives
\[
 \delta_{s+2}(U),\ldots,\delta_{2s+2}(U)\le c.
\]
Substituting these bounds into \eqref{eq:CB-tail} and invoking the first inequality in \eqref{eq:c-bound}, we arrive at
\[
 a\le(s+1)c\le \frac{(s+1)e}{D}a.
\]
Since $m>0$, \eqref{eq:rank-trace} ensures that $a>0$, contradicting the assumption $(s+1)e<D$. Thus $m=0$, and hence $X=-X$.
\end{proof}

\begin{corollary}\label{cor:dimension-four-range}
If $d\ge4$ and $s\ge2$, then every spherical $(2s+1)$-design $X\subset\Sph^{d-1}$ satisfying
\[
 |X|\le 2\binom{d+s-1}{s}+s+1
\]
is antipodal.
\end{corollary}

\begin{proof}
For $d\ge4$ and $s\ge2$, we have
\[
 D=\binom{d+s-1}{s}\ge\binom{s+3}{3},
\]
and
\[
 \binom{s+3}{3}-(s+1)^2=\frac{s(s-1)(s+1)}6>0.
\]
Thus $(s+1)e\le(s+1)^2<D$ whenever $e\le s+1$, and \cref{thm:near-tight} applies.
\end{proof}

\section{Minimum cardinality and antipodality}
\label{sec:degree-five}

On $\Sph^3$, the quadratic evaluation space $\Ecal_2$
has dimension $D_2=10$ and reproducing kernel
\begin{equation}\label{eq:K2}
 K_2(t)=12t^2-2.
\end{equation}
Indeed, $\Ecal_2$ decomposes orthogonally into spherical
harmonics of degrees $0$ and $2$, of dimensions $1$ and $9$,
whose zonal reproducing kernels sum to
$1+3(4t^2-1)=12t^2-2$.
For an antipodal spherical $5$-design
$X=\{\pm u_1,\ldots,\pm u_M\}\subset\Sph^3$
consisting of $M$ distinct antipodal pairs,
\eqref{eq:evaluation-kernel} and \eqref{eq:frame-identity}
show that
\begin{equation}\label{eq:P2}
 P=\frac1M\bigl(K_2(u_i\cdot u_j)\bigr)_{i,j=1}^M
\end{equation}
is an orthogonal projection matrix of rank $10$;
in particular, $M\ge10$.

\begin{proof}[Proof of \cref{thm:N5S3}]\label{proof:N5S3}
Let $X\subset\Sph^3$ be a spherical $5$-design.
M\"oller's lower bound gives $|X|\ge20$.
If $|X|\le23$, then \cref{cor:dimension-four-range}
with $d=4$ and $s=2$ implies that $X$ is antipodal,
so $|X|=2M$ with $M=10$ or $M=11$.

Suppose first that $M=10$.
Then the rank-$10$ projection \eqref{eq:P2}
satisfies $P=I_{10}$, and \eqref{eq:K2} yields
\[
 (u_i\cdot u_j)^2=\frac16\qquad(i\ne j).
\]
Let $G=(u_i\cdot u_j)_{i,j=1}^{10}$ be the Gram matrix
of $u_1,\ldots,u_{10}$, and set
$S=\sqrt6(G-I_{10})$.
Then $S$ is a symmetric integer matrix with zero diagonal
and off-diagonal entries in $\{\pm1\}$.
Since
$\frac1M\sum_{i=1}^M u_iu_i^{\mathsf T}=\frac14I_4$
by second-degree exactness, we have
\[
 G^2=\frac M4G=\frac52G,
\]
which rewrites in terms of $S$ as
\[
 S^2=9I_{10}+\frac{\sqrt6}{2}S.
\]
For $i\ne j$, the $(i,j)$-entry of $S^2$ is an integer,
whereas the $(i,j)$-entry of
$9I_{10}+\frac{\sqrt6}{2}S$ equals
$\pm\sqrt6/2$, a contradiction.

Suppose next that $M=11$.
Since $P_{ii}=K_2(1)/11=10/11$,
the complementary orthogonal projection
$Q=I_{11}-P$ has rank $1$ and diagonal entries $1/11$.
Hence $Q=vv^{\mathsf T}$ for a unit vector
$v\in\R^{11}$ with coordinates
\[
 v_i=\pm\frac1{\sqrt{11}}\qquad(1\le i\le11).
\]
Because the constant function belongs to $\Ecal_2$,
the all-ones vector $\mathbf 1\in\R^{11}$
lies in the column space of $P$, so $Q\mathbf 1=0$
and thus $\sum_{i=1}^{11}v_i=0$.
An odd number of signs $\pm1$ cannot sum to zero,
ruling out $M=11$.
Consequently, $|X|\ge24$.

To verify the matching upper bound, consider the
$24$-cell vertices
\[
 X_{24}=
 \left\{
 \frac{\varepsilon e_i+\eta e_j}{\sqrt2}:
 1\le i<j\le4,\ \varepsilon,\eta\in\{\pm1\}
 \right\}\subset\Sph^3.
\]
Because $X_{24}$ is invariant under independent coordinate
sign changes, every monomial with an odd exponent
averages to zero on $X_{24}$.
Direct evaluation of the remaining nonconstant monomials
of degree at most $5$ gives
\begin{equation}\label{eq:D4-moments}
 \frac1{24}\sum_{x\in X_{24}}x_i^2=\frac14,
 \qquad
 \frac1{24}\sum_{x\in X_{24}}x_i^4=\frac18,
 \qquad
 \frac1{24}\sum_{x\in X_{24}}x_i^2x_j^2
 =\frac1{24}\quad(i\ne j),
\end{equation}
matching their spherical averages on $\Sph^3$.
Thus $X_{24}$ is a spherical $5$-design,
and the minimum cardinality is $24$.
\end{proof}

We now prove that every spherical $5$-design attaining the minimum
cardinality is antipodal. We first establish a Hilbert function bound
for an antipode-free $24$-point design.

\begin{lemma}\label{lem:hilbert-22}
Let $X\subset\Sph^3$ be a $24$-point
spherical $5$-design containing no antipodal pair.
If $h_X(2)=10$ and $h_X(3)=14$, then $h_X(5)\le22$.
\end{lemma}

\begin{proof}
Let $Z=Z_X\subset\PP^3_{\C}$ be the projectivization of $X$, and put
$\delta_j=\delta_j(X)=h_X(j)-h_X(j-1)$.
Since $h_X(2)=10=\dim_\C S_2$ and $h_X(3)=14=\dim_\C S_3-6$,
the space $V=I(Z)_3$ of homogeneous cubics vanishing on $Z$ satisfies
\[
 \dim_\C I(Z)_3=6,\qquad I(Z)_2=0.
\]
Moreover, every $F\in V$ is harmonic: writing its harmonic decomposition as
$F(x)=H_3(x)+|x|^2H_1(x)$ with $H_j$ harmonic of degree $j$,
fourth-degree exactness of $X$ implies that
\[
 \int_{\Sph^3}F(x)\ell(x)\,d\sigma(x)=0
\]
for every linear form $\ell$, forcing $H_1=0$.

\smallskip
\noindent\emph{Step 1: $V$ has no nonconstant common factor.}
A common factor of degree at least $2$ in $\C[x_1,\ldots,x_4]$ would restrict
$V$ to a space of multiples of dimension at most $\dim_\C S_1=4$,
contradicting $\dim_\C V=6$.
Since $V$ is defined over $\R$ (being the complexification of the real
vanishing cubics on $X$), any nonreal linear common factor would appear
together with its complex conjugate, reducing to the previous case.
Suppose instead that $V$ had a real linear common factor; after an orthogonal
change of coordinates, take it to be $x_4$.
Every harmonic cubic divisible by $x_4$ has the form
\begin{equation}\label{eq:harmonicfactor}
 x_4\left(
 y^{\mathsf T}By-\frac{\tr B}{3}x_4^2
 \right),
 \qquad
 y=(x_1,x_2,x_3)^{\mathsf T},
 \quad B=B^{\mathsf T}\in\C^{3\times3}.
\end{equation}
As $B$ varies over symmetric $3\times3$ matrices, the forms
\eqref{eq:harmonicfactor} span a $6$-dimensional space, which must therefore
coincide with $V$.
At any common zero of $V$ with $x_4\ne0$, vanishing of
\eqref{eq:harmonicfactor} for all symmetric $B$ forces
$yy^{\mathsf T}=\frac13x_4^2I_3$, which is impossible since
$\rank(yy^{\mathsf T})\le1$.
Thus every point of $Z$ would lie in the plane $x_4=0$, contradicting
$I(Z)_2=0$. Hence $V$ has no nonconstant common factor.

\smallskip
\noindent\emph{Step 2: $\dim_\C W\ge3$.}
Because $V$ has no nonconstant common factor, its base locus in $\PP^3_{\C}$
has dimension at most $1$.
Choose a general plane $\Pi\simeq\PP^2_{\C}$ disjoint from $Z$.
Restriction from $V$ to $\Pi$ is injective: any element of the kernel is
divisible by the defining linear form $L_\Pi$ of $\Pi$, leaving a quadratic
factor in $I(Z)_2=0$.
Thus $V_\Pi:=V|_\Pi$ has dimension $6$, and for general $\Pi$ it has at most
finitely many base points in $\Pi$.
Choosing a general line $\Lambda\subset\Pi$ avoiding this finite base locus
and equipping $\Lambda\simeq\PP^1_{\C}$ with homogeneous coordinates $(s,t)$,
the restriction $W=V_\Pi|_\Lambda\subset\C[s,t]_3$ is a base-point-free
subspace of binary cubics.

A basis of $V_\Pi$ defines a rational map $\Phi:\Pi\dashrightarrow\PP^5_{\C}$
whose image is nondegenerate (spans $\PP^5_{\C}$) by linear independence of
the six forms.
If $\dim_\C(V_\Pi|_\Lambda)\le2$ for a general line $\Lambda\subset\Pi$,
then $\Phi$ maps every general line into a projective line in $\PP^5_{\C}$.
Pick three general noncollinear points $A,B,C\in\Pi$ with linearly independent
images $\Phi(A),\Phi(B),\Phi(C)$.
Then $\Phi(AB)\subset\Span(\Phi(A),\Phi(B))$, and for general $z\in AB$
the image of the line $Cz$ lies in $\Span(\Phi(A),\Phi(B),\Phi(C))$.
As such lines sweep out a dense subset of $\Pi$, the entire image of $\Phi$
would be contained in a projective plane, contradicting nondegeneracy.
Hence $\dim_\C W\ge3$.

\smallskip
\noindent\emph{Step 3: $sW+tW=\C[s,t]_4$.}
It suffices to check the borderline case $\dim_\C W=3$.
If $\dim_\C(sW+tW)\le4$, then $\dim_\C(sW\cap tW)\ge3+3-4=2$, so there exist
linearly independent binary quadrics $q_1,q_2\in\C[s,t]_2$ such that
$sq_1,tq_1,sq_2,tq_2\in W$.
Since $\dim_\C W=3$, these four cubics satisfy a nontrivial linear relation,
yielding a degree-$1$ syzygy between $q_1$ and $q_2$.
Hence $q_1$ and $q_2$ share a linear factor $h$ and span $h\C[s,t]_1$,
forcing $W=h\C[s,t]_2$ and contradicting base-point-freeness of $W$.
Therefore
\begin{equation}\label{eq:binary-quartics}
 sW+tW=\C[s,t]_4.
\end{equation}

\smallskip
\noindent\emph{Step 4: $\delta_4\le4$, $\delta_5\le4$, and $h_X(5)\le22$.}
Let $S_\Pi=\C[y_0,y_1,y_2]$ be the homogeneous coordinate ring of $\Pi$,
let $J=(V_\Pi)\subset S_\Pi$ be the ideal generated by $V_\Pi$,
and let $\ell\in(S_\Pi)_1$ define $\Lambda$.
By \eqref{eq:binary-quartics}, the graded quotient $S_\Pi/(J,\ell)$ vanishes
in degree $4$, and hence in all degrees $j\ge4$ because it is generated in
degree $1$.
Multiplication by $\ell$ is therefore surjective from $(S_\Pi/J)_{j-1}$ onto
$(S_\Pi/J)_j$ for every $j\ge4$.
Since $\dim_\C(S_\Pi)_3=10$ and $\dim_\C V_\Pi=6$, we have
$\dim_\C(S_\Pi/J)_3=4$, and thus
\begin{equation}\label{eq:degree45}
 \dim_\C(S_\Pi/J)_4\le4,
 \qquad
 \dim_\C(S_\Pi/J)_5\le4.
\end{equation}
Because $\Pi$ avoids $Z$, its defining linear form $L_\Pi\in S_1$ is a
non-zero-divisor on $R=S/I(Z)$, so by \eqref{eq:hyperplane-difference} the
Artinian reduction $R/(L_\Pi)$ has Hilbert function $\delta_j$.
Since $V\subset I(Z)_3$, the algebra $R/(L_\Pi)$ is a graded quotient of
$S_\Pi/J$, and \eqref{eq:degree45} yields $\delta_4\le4$ and $\delta_5\le4$.
Consequently,
\[
 h_X(5)=h_X(3)+\delta_4+\delta_5\le14+4+4=22.
 \qedhere
\]
\end{proof}

\begin{theorem}\label{thm:antipodal}
Every spherical $5$-design consisting
of $24$ distinct points on $\Sph^3$ is antipodal.
\end{theorem}

\begin{proof}
Let $U=\{x\in X:-x\notin X\}$ be the set of unpaired
points of $X$, and put $m=|U|$.
Since $X\setminus U$ partitions into complete antipodal
pairs and $|X|=24$, the integer $m$ is even.
Suppose toward a contradiction that $m>0$, and set
\[
 a=h_U(2),\qquad c=h_U(3)-h_U(2).
\]
Applying the argument in the proof of \cref{thm:near-tight} with $d=4$,
$s=2$, $D=10$, $N=24$, and $e=4$, we obtain from
\eqref{eq:rank-trace}--\eqref{eq:c-bound} that
\begin{equation}\label{eq:basicbounds}
 10m\le24a,\qquad 2a+c\le m,\qquad 1\le a\le10,\qquad 0\le c\le\frac25a\le4,
\end{equation}
and that $Z_U$ satisfies $\CB(5)$.
Moreover, as in \eqref{eq:CB-tail}, whenever $c\le3$,
\cref{lem:CB-Hilbert}(i)--(ii) imply $a\le3c$.
Inspecting all integer triples $(m,a,c)$ with $m$ even
that satisfy \eqref{eq:basicbounds} and $a\le3c$ for $c\le3$
leaves only three possibilities:
\begin{equation}\label{eq:threecases}
 (m,a,c)\in
 \bigl\{(12,5,2),\ (14,6,2),\ (24,10,4)\bigr\}.
\end{equation}
We rule out the two partially paired cases first,
and then the completely unpaired case.

Suppose that $m=12$ or $m=14$, and put
$M=(24-m)/2\in\{6,5\}$.
Choose one representative $v_i$ from each of the
$M$ complete antipodal pairs in $X\setminus U$,
and let
$L=A_{\{v_1,\ldots,v_M\},2}$
be the associated $M\times10$ quadratic evaluation matrix.
Decomposing $A_{X,2}^{\mathsf T}A_{X,2}$
over $U$ and $X\setminus U$ gives
\begin{equation}\label{eq:mixedidentity}
 A_{U,2}^{\mathsf T}A_{U,2}
 +2L^{\mathsf T}L=24I_{10}.
\end{equation}
In both cases $(12,5,2)$ and $(14,6,2)$
of \eqref{eq:threecases}, we have $10-a=M-1$.
On the $(10-a)$-dimensional kernel of $A_{U,2}$,
\eqref{eq:mixedidentity} shows that $L^{\mathsf T}L$
acts as multiplication by $12$.
Since $L^{\mathsf T}L\preceq12I_{10}$,
it follows that $12I_M-LL^{\mathsf T}$ is positive
semidefinite of rank at most $1$.
Its diagonal entries equal $12-K_2(1)=2$, so
\[
 12I_M-LL^{\mathsf T}
 =2\varepsilon\varepsilon^{\mathsf T},
 \qquad\varepsilon\in\{-1,1\}^M.
\]
By \eqref{eq:K2},
$(LL^{\mathsf T})_{ij}=12(v_i\cdot v_j)^2-2$.
Comparing off-diagonal entries shows that
$v_i\perp v_j$ whenever $\varepsilon_i=\varepsilon_j$,
whereas $|v_i\cdot v_j|=1/\sqrt3$
whenever $\varepsilon_i=-\varepsilon_j$.

Since $\R^4$ admits at most four mutually orthogonal
unit vectors while $M\ge5$, both sign classes
$\{\varepsilon_i=1\}$ and $\{\varepsilon_i=-1\}$
are nonempty.
Applying Bessel's inequality to a unit vector in one
sign class against the orthonormal set formed by the
opposite class shows that neither class can have more
than three elements; thus the unordered pair of class
sizes is $\{3,2\}$ or $\{3,3\}$.
Choose an orthonormal triple $w_1,w_2,w_3$
forming a class of size $3$.
Equality in Bessel's inequality forces each of the
remaining $M-3\ge2$ vectors in the opposite class
to lie in $\Span(w_1,w_2,w_3)$ with coordinates
$\pm1/\sqrt3$ relative to $(w_1,w_2,w_3)$.
However, the inner product of any two such vectors
is a sum of three terms $\pm1/3$ and therefore cannot
vanish, contradicting orthogonality within the second
sign class.

It remains to treat $(m,a,c)=(24,10,4)$.
Here $U=X$ is antipode-free, with
$h_X(2)=10$ and $h_X(3)=14$.
By \cref{lem:hilbert-22}, $h_X(5)\le22$,
so $\dim E_5(X)^\perp\ge2$ in $\R^X$.
Since the all-ones vector $\mathbf 1$ lies in
$E_5(X)^\perp$ by quintic exactness, we may choose
a nonconstant real vector $w\in E_5(X)^\perp$.
Because $E_2(X)\perp E_3(X)$ and
$\dim E_2(X)+\dim E_3(X)=10+14=24$,
we have $E_3(X)=E_2(X)^\perp$.

Writing $\langle\cdot,\cdot\rangle$ for the standard
inner product on $\R^X$, we obtain for all $q\in E_2(X)$
and $r\in E_3(X)$ that their pointwise product $qr$ lies
in $E_5(X)$, and hence
\[
 \langle \diag(w)q,r\rangle
 =\langle w,qr\rangle=0.
\]
Thus the multiplication operator $\diag(w)$ maps
$E_2(X)$ into $E_3(X)^\perp=E_2(X)$.
Since $\diag(w)$ is self-adjoint, every spectral
projection onto a level set of $w$ also leaves
$E_2(X)$ invariant and therefore commutes with
the orthogonal projection
\[
 P=\frac1{24}A_{X,2}A_{X,2}^{\mathsf T}
\]
onto $E_2(X)$.
Consequently, $P$ is block diagonal with respect
to the level sets of $w$.
For each nonempty level set $T\subset X$,
the principal submatrix $P_T$ is an orthogonal
projection with constant diagonal $10/24=5/12$, so
\[
 h_T(2)=\rank P_T=\tr P_T=\frac{5|T|}{12}\in\Z.
\]
Since $|X|=24$ and $w$ is nonconstant,
$X$ partitions into exactly two level sets $T_1$ and
$T_2$ of cardinality $12$, each satisfying
$h_{T_i}(2)=5$.
Similarly, $I-P$ projects onto $E_3(X)$ and restricts
on each $T_i$ to an orthogonal projection of rank
$12-5=7$, giving $h_{T_i}(3)=7$.

If $\Span_{\R}(T_i)=\R^4$ for some $i$, then
$h_{T_i}(1)=4$, whence $\delta_2(T_i)=5-4=1$
and $\delta_3(T_i)=7-5=2$, violating
\cref{lem:CB-Hilbert}(ii) at $j=2$.
Therefore each $T_i$ lies in a linear hyperplane
of $\R^4$.
The product of the defining linear forms of these
two hyperplanes is a nonzero homogeneous quadratic
vanishing on $T_1\cup T_2=X$, contradicting
$h_X(2)=10$.
This eliminates the final case of \eqref{eq:threecases}
and proves that $X=-X$.
\end{proof}
\section{Classification of 24-point spherical \texorpdfstring{$5$}{5}-designs}
\label{sec:classification-proof}

By \cref{thm:antipodal}, every $24$-point spherical $5$-design on
$\Sph^3$ consists of twelve antipodal pairs. We associate a unit complex
number with each pair using the orthogonal complement of the quadratic
evaluation space. We determine the possible arrangements of these
complex numbers and then recover the four regular hexagons in
\eqref{eq:family}.

\subsection{A representation by unit complex numbers}\label{sec:phase}

Let $X\subset\Sph^3$ be a $24$-point spherical $5$-design. By
\cref{thm:antipodal}, we may write
\begin{equation}\label{eq:pairset}
 X=\{\pm u_1,\ldots,\pm u_{12}\},\qquad u_i\in\Sph^3,
\end{equation}
where the lines $\R u_1,\ldots,\R u_{12}$ are distinct. Put
$A=A_{\{u_1,\ldots,u_{12}\},2}$. Since $\Ecal_2$ consists of even
functions, \eqref{eq:frame-identity} gives
\[
 A^{\mathsf T}A=12I_{10}.
\]
The reproducing kernel in \eqref{eq:K2} gives the Gram matrix
\[
 K=AA^{\mathsf T}=\bigl(12(u_i\cdot u_j)^2-2\bigr)_{i,j=1}^{12}.
\]
Consequently,
\[
 P=\frac1{12}K,\qquad Q=I_{12}-P
\]
are orthogonal projections of ranks $10$ and $2$, respectively, with
$P_{ii}=5/6$ and $Q_{ii}=1/6$.

Choose an orthonormal basis of the image of $Q$ and let the columns of
$W\in\R^{12\times2}$ be the two basis vectors multiplied by $\sqrt6$.
Then $Q=WW^{\mathsf T}/6$. Since every diagonal entry of $Q$ is $1/6$,
each row of $W$ is a unit vector in $\R^2$. Write its $i$th row as
$(\cos\theta_i,\sin\theta_i)$ and set $z_i=e^{i\theta_i}$.
We have
\begin{equation}\label{eq:complement}
 K=12I_{12}-2WW^{\mathsf T},\qquad
 W^{\mathsf T}W=6I_2,\qquad W^{\mathsf T}A=0.
\end{equation}
Comparing the off-diagonal entries in the first identity gives, for
$i\ne j$,
\begin{equation}\label{eq:phase-rel}
 (u_i\cdot u_j)^2
 =\frac{1-\cos(\theta_i-\theta_j)}6
 =\frac{|z_i-z_j|^2}{12}.
\end{equation}
The numbers $z_1,\ldots,z_{12}$ need not be distinct. A different
orthonormal basis of the image of $Q$ replaces them either by
$\lambda z_1,\ldots,\lambda z_{12}$ or by
$\lambda\overline z_1,\ldots,\lambda\overline z_{12}$ for some
$\lambda\in\Sph^1$.

The constant function and the coordinate products $x_ax_b$ belong to
$\Ecal_2$. Thus $W^{\mathsf T}A=0$ gives the first and third identities
below. The identity $W^{\mathsf T}W=6I_2$ gives the second, and exactness
for quadratic polynomials gives the fourth:
\begin{equation}\label{eq:base-moments}
 \sum_{i=1}^{12}z_i=\sum_{i=1}^{12}z_i^2=0,\qquad
 \sum_{i=1}^{12}z_i u_iu_i^{\mathsf T}=0,\qquad
 \sum_{i=1}^{12}u_iu_i^{\mathsf T}=3I_4.
\end{equation}

Conversely, suppose that $u_1,\ldots,u_{12}\in\Sph^3$ and
$z_1,\ldots,z_{12}\in\Sph^1$ satisfy \eqref{eq:phase-rel} for all
$i\ne j$. Define $A$ and $W$ as above. Then
\[
 AA^{\mathsf T}=12I_{12}-2WW^{\mathsf T}\succeq0,
 \qquad \tr(W^{\mathsf T}W)=12.
\]
It follows that $W^{\mathsf T}W\preceq6I_2$. Together with the trace
identity, this gives
\[
 W^{\mathsf T}W=6I_2,\qquad
 \frac1{12}AA^{\mathsf T}=I_{12}-\frac16WW^{\mathsf T}.
\]
The matrix on the right is an orthogonal projection of rank $10$.
Hence $A^{\mathsf T}A=12I_{10}$. Moreover, for $i\ne j$,
\[
 (u_i\cdot u_j)^2=\frac{|z_i-z_j|^2}{12}\le\frac13<1,
\]
so the $24$ points $\pm u_i$ are distinct. Since products of two
homogeneous quadratics span $\Hom_4(\R^4)$, the identity
$A^{\mathsf T}A=12I_{10}$ gives exactness in degree $4$. It also gives
exactness in degrees $0$ and $2$, by multiplying a polynomial by a
suitable power of $|x|^2$. All odd-degree moments vanish by antipodality.
Thus $\{\pm u_1,\ldots,\pm u_{12}\}$ is a spherical $5$-design, and the
numbers $z_i$ are obtained from its quadratic evaluation matrix as above.

\begin{lemma}\label{lem:doubling}
Let $z_1,\ldots,z_{12}\in\Sph^1$ be the numbers obtained from a
$24$-point spherical $5$-design by \eqref{eq:complement}.
There is a $24$-point spherical $5$-design for which the corresponding
numbers are $z_1^2,\ldots,z_{12}^2$. In particular, for every integer
$k\ge0$,
\begin{equation}\label{eq:powers-two}
 \sum_{i=1}^{12}z_i^{2^k}=0.
\end{equation}
\end{lemma}

\begin{proof}
Write $z_i=e^{i\theta_i}$, put $\phi_i=\theta_i/2$, and define the
$8\times12$ matrix $B$ by its columns
\[
 b_i=\sqrt{\frac23}
 \begin{pmatrix}\cos\phi_i\,u_i\\\sin\phi_i\,u_i\end{pmatrix}.
\]
Taking real and imaginary parts in \eqref{eq:base-moments}, we obtain
\[
 \sum_{i=1}^{12}\cos\theta_i\,u_iu_i^{\mathsf T}
 =\sum_{i=1}^{12}\sin\theta_i\,u_iu_i^{\mathsf T}=0,
 \qquad \sum_{i=1}^{12}u_iu_i^{\mathsf T}=3I_4.
\]
The half-angle identities now yield
\begin{align*}
 BB^{\mathsf T}
 &=\frac13\sum_{i=1}^{12}
 \begin{pmatrix}
 (1+\cos\theta_i)u_iu_i^{\mathsf T}&\sin\theta_i\,u_iu_i^{\mathsf T}\\
 \sin\theta_i\,u_iu_i^{\mathsf T}&(1-\cos\theta_i)u_iu_i^{\mathsf T}
 \end{pmatrix}\\
 &=\begin{pmatrix}I_4&0\\0&I_4\end{pmatrix}=I_8.
\end{align*}
Choose $C\in\R^{4\times12}$ so that its rows form an orthonormal
basis of the orthogonal complement of the row space of $B$. Then
\[
 B^{\mathsf T}B+C^{\mathsf T}C=I_{12}.
\]
If $c_i$ is the $i$th column of $C$, comparison of diagonal entries
gives
\[
 |c_i|^2=1-|b_i|^2=\frac13,\qquad v_i=\sqrt3\,c_i\in\Sph^3.
\]
For $i\ne j$, comparison of off-diagonal entries gives
\begin{align*}
 v_i\cdot v_j
 &=-3b_i\cdot b_j
 =-2(u_i\cdot u_j)\cos\frac{\theta_i-\theta_j}{2},\\
 (v_i\cdot v_j)^2
 &=\frac23\bigl(1-\cos(\theta_i-\theta_j)\bigr)
 \cos^2\frac{\theta_i-\theta_j}{2}\\
 &=\frac13\sin^2(\theta_i-\theta_j)
 =\frac{|z_i^2-z_j^2|^2}{12}.
\end{align*}
The converse to \eqref{eq:phase-rel} therefore applies to the vectors
$v_i$ and the numbers $z_i^2$. Thus $\{\pm v_1,\ldots,\pm v_{12}\}$
is a spherical $5$-design with the required representation. Repeating
the construction and using the first identity in \eqref{eq:base-moments}
at each step proves \eqref{eq:powers-two}.
\end{proof}

\subsection{Power sums and equilateral triangles}\label{sec:phase-rigidity}

Let $z_1,\ldots,z_{12}$ be the unit complex numbers constructed in
\cref{sec:phase}. We show that they form four equilateral triangles on
$\Sph^1$, allowing repeated vertices from different triangles. The
proof uses the first six identities in \eqref{eq:powers-two} and the
fact that the vectors $u_i$ lie in $\R^4$.

\begin{lemma}\label{lem:cyclotomic}
For any prime $p\ge5$, there are no $\lambda\in\Sph^1$ and primitive
$p$th root of unity $\zeta$ such that
$\lambda,\lambda\zeta,\ldots,\lambda\zeta^{p-1}$ all occur among
$z_1,\ldots,z_{12}$.
\end{lemma}

\begin{proof}
Suppose that five of the $z_i$ are distinct vertices of such a regular
$p$-gon. Relabel their indices as $1,\ldots,5$ and put
$g_{ij}=u_i\cdot u_j$. For $i\ne j$, \eqref{eq:phase-rel} gives
\[
 12g_{ij}^2=2-\zeta^{a_{ij}}-\zeta^{-a_{ij}}
\]
for some integer $a_{ij}$. The numbers $g_{ij}$ are therefore algebraic.
Let $L$ be a number field containing $\zeta$ and all $g_{ij}$, and let
$\mathcal O_L$ be its ring of algebraic integers. Since
\[
 (12g_{ij})^2=12(2-\zeta^{a_{ij}}-\zeta^{-a_{ij}}),
\]
the numbers $12g_{ij}$ belong to $\mathcal O_L$.

Choose a prime ideal $\mathfrak p\subset\mathcal O_L$ lying above $p$,
so that $\mathfrak p\cap\Z=p\Z$. In the residue field
$\mathcal O_L/\mathfrak p$ of characteristic $p$,
\[
 (\zeta-1)^p=\zeta^p-1=0,
 \qquad \zeta=1.
\]
Thus $12g_{ij}=0$ in this field whenever $i\ne j$. For the Gram matrix
$G_5=(g_{ij})_{i,j=1}^5$, we obtain
\[
 12G_5\equiv12I_5\pmod{\mathfrak p},\qquad
 \det(12G_5)\equiv12^5\not\equiv0\pmod{\mathfrak p}.
\]
The last inequality follows from $p\ge5$. Hence $G_5$ is nonsingular,
contrary to $\rank G_5\le4$.
\end{proof}

\begin{proposition}\label{prop:phase-triangles}
There exist $\eta_1,\ldots,\eta_4\in\Sph^1$ such that
\[
 \{z_1,\ldots,z_{12}\}
 =\bigsqcup_{j=1}^4\{\eta_j,\eta_j\omega,\eta_j\omega^2\},
\]
where the equality and the union count multiplicities and
$\omega=e^{2\pi i/3}$.
\end{proposition}

\begin{proof}
Define
\[
 F(t)=\prod_{i=1}^{12}(1-z_it)=\sum_{j=0}^{12}a_jt^j,
 \qquad p_m=\sum_{i=1}^{12}z_i^m.
\]
By \eqref{eq:powers-two},
\[
 p_1=p_2=p_4=p_8=p_{16}=p_{32}=0.
\]
Since every $z_i$ has modulus $1$, the coefficients satisfy
$|a_{12}|=1$ and $a_{12-j}=a_{12}\overline{a_j}$ for $0\le j\le12$.
Newton's identities give
\[
 p_1=p_2=p_4=0\quad\Longrightarrow\quad a_1=a_2=a_4=0,
\]
and hence $a_{11}=a_{10}=a_8=0$. Therefore
\begin{equation}\label{eq:rootpoly}
 \begin{aligned}
 F(t)&=1+at^3+bt^5+ct^6+dt^7+et^9+ft^{12},\\
 d&=f\overline b,\qquad e=f\overline a.
 \end{aligned}
\end{equation}
The power series at $t=0$ satisfies
\[
 \log F(t)=-\sum_{m\ge1}\frac{p_m}{m}t^m.
\]
For a power series $H(t)$, write $[t^m]H(t)$ for the coefficient of
$t^m$. Using \eqref{eq:rootpoly},
\[
 -\frac{p_8}{8}=[t^8]\log F(t)=-ab.
\]
Thus $ab=0$. If $b=0$, then $d=0$, and
\[
 F(t)=1+at^3+ct^6+et^9+ft^{12},\qquad F(\omega t)=F(t).
\]
The multiset of roots, and therefore its multiset of reciprocals
$z_1,\ldots,z_{12}$, is invariant under multiplication by $\omega$.
Each orbit under this multiplication has three elements, which proves
the desired decomposition.

It remains to exclude $b\ne0$. In this case $a=e=0$, so
\[
 F(t)=1+bt^5+ct^6+dt^7+ft^{12}.
\]
In the expansion of $\log F(t)$, the only contribution of degree $16$
comes from $16=5+5+6$. Hence
\[
 0=-\frac{p_{16}}{16}=[t^{16}]\log F(t)=b^2c,
\]
which implies $c=0$. Similarly, the contributions of degree $32$ come
from $32=5\cdot5+7$ and $32=4\cdot5+12$. Therefore
\[
 0=-\frac{p_{32}}{32}=[t^{32}]\log F(t)=b^4(f-bd).
\]
We conclude that
\[
 f=bd,\qquad F(t)=(1+bt^5)(1+dt^7).
\]
Since $b\ne0$ and all roots of $F$ have modulus $1$, the reciprocals of
the five roots of $1+bt^5$ form a regular pentagon among the $z_i$.
This contradicts \cref{lem:cyclotomic}. Thus $b=0$ and the proof is
complete.
\end{proof}

\subsection{Great circles and Hopf fibres}\label{sec:recognition}

We first show that the arrangement of the unit complex numbers obtained
in \cref{prop:phase-triangles} forces six points of the original design
to lie on a great circle. We then show that the remaining eighteen
points are contained in three Hopf fibres.

\begin{proposition}\label{prop:triad}
Let $X$ be a $24$-point spherical $5$-design on $\Sph^3$. If three of
the corresponding numbers $z_i$ are the vertices of an equilateral
triangle, then $X$ contains six points on a great circle.
\end{proposition}

\begin{proof}
Relabel the indices and multiply all $z_i$ by a common unit complex
number so that $z_1=1$, $z_2=\omega$, and $z_3=\omega^2$.
By \eqref{eq:phase-rel},
\[
 |u_1\cdot u_2|=|u_2\cdot u_3|=|u_3\cdot u_1|=\frac12.
\]
If $u_1,u_2,u_3$ lie in a two-dimensional subspace of $\R^4$, then
the six points $\pm u_1,\pm u_2,\pm u_3$ lie on a great circle.
Otherwise, their Gram matrix $G_3$ is nonsingular and
\[
 \det G_3=\frac14+2(u_1\cdot u_2)(u_2\cdot u_3)(u_3\cdot u_1)>0.
\]
The product of the three inner products must then equal $1/8$.
Changing the signs of the $u_i$ gives $u_i\cdot u_j=1/2$ for
$1\le i<j\le3$. Since the Gram matrix determines a configuration up to
an orthogonal transformation, we may assume
\begin{equation}\label{eq:anchors}
 u_1=\frac{e_2+e_3}{\sqrt2},\qquad
 u_2=\frac{e_3+e_1}{\sqrt2},\qquad
 u_3=\frac{e_1+e_2}{\sqrt2}.
\end{equation}

Suppose that no three of the twelve lines $\R u_i$ lie in a common
two-dimensional subspace. Write one of the remaining nine vectors as
$x=(a,b,c,t)$ and its associated unit complex number as $e^{2i\phi}$.
By \eqref{eq:phase-rel}, the three numbers $x\cdot u_1$,
$x\cdot u_2$, and $x\cdot u_3$ equal, up to signs,
\[
 \frac{\sin\phi}{\sqrt3},\qquad
 \frac{\sin(\phi-\pi/3)}{\sqrt3},\qquad
 \frac{\sin(\phi-2\pi/3)}{\sqrt3}.
\]
Since
\[
 \sin\phi-\sin(\phi-\pi/3)+\sin(\phi-2\pi/3)=0,
\]
there are signs for which a signed sum of $b+c$, $c+a$, and $a+b$
vanishes. Up to an overall sign, the four possible sums are
$2(a+b+c)$, $2a$, $2b$, and $2c$. Consequently,
\begin{equation}\label{eq:abc}
 abc(a+b+c)=0.
\end{equation}
Also, the sum of the squares of the three inner products is $1/2$.
By \eqref{eq:anchors}, this gives
\[
 (a+b)^2+(b+c)^2+(c+a)^2=1.
\]
Together with $a^2+b^2+c^2+t^2=1$, it yields
\begin{equation}\label{eq:tcondition}
 t^2=(a+b+c)^2.
\end{equation}

Write $u_i=(a_i,b_i,c_i,t_i)$. Exactness for the four polynomials
$x_1x_2x_3x_\ell$ with $1\le\ell\le4$ gives
\[
 \sum_{i=1}^{12}a_ib_ic_i u_i=0.
\]
The first three terms vanish by \eqref{eq:anchors}. By
\eqref{eq:abc} and \eqref{eq:tcondition}, every remaining vector with
$a_ib_ic_i\ne0$ belongs to the two-dimensional subspace
\[
 L=\{(a,b,c,t)\in\R^4:a+b+c=0,\ t=0\}.
\]
By assumption, $L$ contains at most two of the twelve lines, and their
representatives are linearly independent. The vector identity therefore
forces all coefficients to vanish. Thus, for every $4\le i\le12$,
\begin{equation}\label{eq:abczero}
 a_ib_ic_i=0.
\end{equation}

We next use exactness in degree $4$ to obtain, in the notation above,
\begin{equation}\label{eq:fourth-moments}
 \sum_{i=1}^{12}b_i^3c_i=\sum_{i=1}^{12}b_ic_i^3=0,
 \qquad \sum_{i=1}^{12}b_i^2c_i^2=\frac12.
\end{equation}
The corresponding vector sums are
\[
 \sum_{i=1}^{12}b_ic_i(b_i+c_i)\binom{b_i}{c_i}
 =\binom{1/2}{1/2},\qquad
 \sum_{i=1}^{12}b_ic_it_i\binom{b_i}{c_i}=0.
\]
The first sum receives its entire prescribed value from $u_1$, and
the second receives no contribution from $u_1,u_2,u_3$. Subtracting
the first three terms yields
\begin{equation}\label{eq:residualsums}
 \sum_{i=4}^{12}b_ic_i(b_i+c_i)\binom{b_i}{c_i}=0,
 \qquad \sum_{i=4}^{12}b_ic_it_i\binom{b_i}{c_i}=0.
\end{equation}
For every index with $b_ic_i(b_i+c_i)\ne0$, the relations
\eqref{eq:abczero} and \eqref{eq:tcondition} imply
$a_i=0$ and $t_i=\pm(b_i+c_i)$. Let $J_+$ and $J_-$ be the sets of
such indices with the respective signs. Indices outside these sets
contribute zero to both sums in \eqref{eq:residualsums}. Adding and
subtracting the two identities gives
\[
 \sum_{i\in J_+}b_ic_i(b_i+c_i)\binom{b_i}{c_i}=0,
 \qquad
 \sum_{i\in J_-}b_ic_i(b_i+c_i)\binom{b_i}{c_i}=0.
\]
For either sign, the corresponding vectors belong to
\[
 L_\pm=\{(a,b,c,t)\in\R^4:a=0,\ t=\pm(b+c)\}.
\]
The projection from $L_\pm$ to the $(b,c)$-coordinates is injective.
Since each $L_\pm$ contains at most two of the lines $\R u_i$, the
nonzero vectors $(b_i,c_i)$ in each sum are linearly independent.
Both index sets must therefore be empty. Permuting the first three
coordinates gives, for every $4\le i\le12$,
\begin{equation}\label{eq:pairconditions}
 a_ib_i(a_i+b_i)=a_ic_i(a_i+c_i)=b_ic_i(b_i+c_i)=0.
\end{equation}

By \eqref{eq:abczero} and \eqref{eq:pairconditions}, at most two of the
first three coordinates of each remaining vector are nonzero. If two
are nonzero, they are negatives of one another and $t_i=0$. If exactly
one is nonzero, its absolute value equals $|t_i|$ by
\eqref{eq:tcondition}. Thus the remaining nine lines must belong to
the set of nine lines
\begin{equation}\label{eq:nine-axes}
 \{\R(e_j-e_k):1\le j<k\le3\}
 \ \cup\ \{\R(e_j\pm e_4):1\le j\le3\}.
\end{equation}
Since all twelve lines are distinct, every line in \eqref{eq:nine-axes}
occurs. Together with \eqref{eq:anchors}, they form the twelve lines
of the $D_4$ root system. In particular,
\[
 e_1-e_3=(e_1-e_2)+(e_2-e_3),
\]
so three of the lines lie in a common two-dimensional subspace. This
contradicts our assumption and proves the proposition.
\end{proof}

\begin{proposition}\label{prop:circle}
If a $24$-point spherical $5$-design on $\Sph^3$ contains six points
on a great circle, then it is orthogonally equivalent to a member of
the family \eqref{eq:family}.
\end{proposition}

\begin{proof}
Identify $\R^4$ with $\C^2$ so that the given great circle is
$C_0=\{(z,0):|z|=1\}$. In the coordinates
$(z,w)=(\sqrt{s}e^{i\alpha},\sqrt{1-s}e^{i\beta})$ on $\Sph^3$,
normalized surface measure has the form
$ds\,d\alpha\,d\beta/(2\pi)^2$ for $0<s<1$.
Put $L(z,w)=(3|z|^2-1)/2$. Since $L^2$ has degree $4$,
\begin{equation}\label{eq:circlebound}
 \sum_{x\in X}L(x)^2
 =24\int_0^1\frac{(3s-1)^2}{4}\,ds=6.
\end{equation}
Every point on $C_0$ satisfies $L(x)^2=1$, and all other contributions
are nonnegative. Thus $|X\cap C_0|=6$ and $L(x)=0$ on $X\setminus C_0$.
Writing $Y=X\setminus C_0$, we have $|Y|=18$, and every point of $Y$
lies on the torus defined by $|z|^2=1/3$ and $|w|^2=2/3$. We use the
parametrization
\begin{equation}\label{eq:torus}
 (z,w)=\left(\frac1{\sqrt3}e^{i\alpha},
 \sqrt{\frac23}e^{i\beta}\right).
\end{equation}

For $j=1,2,3$, the polynomial $L(z,w)z^j$ has degree at most $5$
and spherical mean zero. It vanishes on $Y$ and equals $z^j$ on $C_0$.
Writing $X\cap C_0=\{(\xi_1,0),\ldots,(\xi_6,0)\}$, we obtain
for $j=1,2,3$ that
\[
 \sum_{i=1}^6\xi_i^j=0.
\]
Newton's identities and the symmetry of the coefficients of a
polynomial whose roots have modulus $1$ give
\[
 \prod_{i=1}^6(t-\xi_i)=t^6-c,\qquad |c|=1.
\]
Hence $X\cap C_0$ is a regular hexagon.

We now determine $Y$. For an integer $k$, put
$k_+=\max(k,0)$ and $k_-=\max(-k,0)$, and use the analogous notation
for an integer $l$. If $0<|k|+|l|\le5$, then the monomial
$z^{k_+}\overline z^{k_-}w^{l_+}\overline w^{l_-}$ has degree at most
$5$ and spherical mean zero. Its sum over $X\cap C_0$ also vanishes:
if $l\ne0$, it vanishes pointwise; if $l=0$, this follows from the
regular hexagon. On $Y$, the monomial equals
\[
 3^{-|k|/2}(2/3)^{|l|/2}e^{i(k\alpha+l\beta)}.
\]
Consequently, for all integers $k,l$ with $0<|k|+|l|\le5$,
\begin{equation}\label{eq:fourier}
 \sum_{(z,w)\in Y}e^{i(k\alpha+l\beta)}=0.
\end{equation}
Here the angles $\alpha,\beta$ are those in \eqref{eq:torus}.

Set $u=e^{i(\alpha+\beta)}$ and $v=e^{i(\alpha-\beta)}$, and define
three sets of functions on the torus:
\[
 \mathcal B=\{u^av^b:0\le a,b\le2,\ a,b\in\Z\},\qquad
 \mathcal F_1=\mathcal B\cup e^{i\alpha}\mathcal B,\qquad
 \mathcal F_2=\mathcal B\cup e^{i\beta}\mathcal B.
\]
A function $e^{i(k\alpha+l\beta)}$ is determined by its integer pair
$(k,l)$. In the coordinates $(k+l,k-l)$, the pairs for $\mathcal F_1$
and $\mathcal F_2$ form, respectively, the sets
\begin{align*}
 &\{0,2,4\}^2\cup\{1,3,5\}^2\subset[0,5]^2,\\
 &\{0,2,4\}^2\cup\bigl(\{1,3,5\}\times\{-1,1,3\}\bigr)
 \subset[0,5]\times[-1,4].
\end{align*}
Using $|k|+|l|=\max\{|k+l|,|k-l|\}$, we see that for two distinct
functions in the same set, the difference of their integer pairs
has sum of absolute values at most $5$. By \eqref{eq:fourier}, for each $j=1,2$ and $f,g\in\mathcal F_j$,
\[
 \frac1{18}\sum_{x\in Y}f(x)\overline{g(x)}
 =\begin{cases}1,&f=g,\\0,&f\ne g.\end{cases}
\] Both sets have $18$ elements. Hence, if $M_j$ is
the $18\times18$ matrix of their values on $Y$, divided by $\sqrt{18}$,
then
\[
 M_j^*M_j=I_{18},\qquad M_jM_j^*=I_{18}.
\]

Let $(\alpha,\beta)$ and $(\alpha',\beta')$ correspond to distinct
points of $Y$, and set $U=u/u'$ and $V=v/v'$, where $u',v'$ are
defined using $\alpha',\beta'$. Orthogonality of the corresponding
rows of $M_1$ and $M_2$ gives
\begin{align}
 (1+U+U^2)(1+V+V^2)(1+e^{i(\alpha-\alpha')})&=0,\label{eq:row1}\\
 (1+U+U^2)(1+V+V^2)(1+e^{i(\beta-\beta')})&=0.\label{eq:row2}
\end{align}
If neither $U$ nor $V$ belongs to $\{\omega,\omega^2\}$, then
$e^{i(\alpha-\alpha')}=e^{i(\beta-\beta')}=-1$, so the points are
antipodal and $U=V=1$. In every case, the ordered pairs
$(u^3,v^3)$ and $((u')^3,(v')^3)$ agree in at least one coordinate.
If two such pairs have different first coordinates, they have the same
second coordinate. Every other pair must agree with at least one
coordinate of both, so its second coordinate has that same value.
Thus either $u^3$ or $v^3$ is constant on $Y$.

The orthogonal transformation $(z,w)\mapsto(z,\overline w)$ fixes
$C_0$ and interchanges $u$ and $v$. We may therefore assume that
$v^3$ is constant. It follows that $v$ takes at most three values. For
any fixed $v$, \eqref{eq:row1}--\eqref{eq:row2} imply that two points
which are not antipodal must have $U\in\{\omega,\omega^2\}$. Thus $u$
takes at most three values for each $v$. Moreover,
\[
 e^{2i\alpha}=uv,\qquad e^{i\beta}=ue^{-i\alpha},
\]
so each pair $(u,v)$ determines at most two points, which are
antipodal. We obtain
\[
 18=|Y|\le3\cdot3\cdot2=18.
\]
Equality forces all three bounds to be attained. In particular, for
some $v_0\in\Sph^1$, the values of $v$ are $v_0\omega^j$ for
$j=0,1,2$. For each of these values, say $v=\nu$, the three values of
$u$ are $u_0,u_0\omega,u_0\omega^2$ for some $u_0\in\Sph^1$.
Consequently,
\[
 (e^{i\alpha})^6=(uv)^3=(u_0\nu)^3,
 \qquad e^{i\beta}=\overline\nu\,e^{i\alpha}.
\]
The six points with this value of $v$ form a regular hexagon in a
Hopf fibre.

Under the Hopf map, the circle $C_0$ and the three other fibres have
images
\[
 (0,1),\qquad
 \left(\frac{2\sqrt2}{3}v_0\omega^j,-\frac13\right),
 \qquad j=0,1,2.
\]
Their pairwise real inner products equal $-1/3$, so the four images
form a regular tetrahedron. The unitary transformation
$(z,w)\mapsto(z,v_0 w)$ sends these images to the four points
$\pi(a_0),\ldots,\pi(a_3)$ in \eqref{eq:base-lines}, possibly after
permuting the last three. Since each of the four fibres contains a
regular hexagon, the resulting design is
\[
 \bigcup_{j=0}^3\{\lambda_j\zeta a_j:\zeta\in\mu_6\}
 =\mathcal X(\lambda_0,\lambda_1,\lambda_2,\lambda_3)
\]
for suitable $\lambda_0,\ldots,\lambda_3\in\Sph^1$. Multiplication by
$\overline{\lambda_0}$ gives the required normalization.
\end{proof}

\begin{proof}[Proof of \cref{thm:classification}]
We first prove that every member of \eqref{eq:family} is a spherical
$5$-design. Let $P$ be a polynomial of real total degree at most $5$ on
$\C^2$, and define its average on a Hopf fibre by
\[
 \overline P(a)=\frac1{2\pi}\int_0^{2\pi}P(e^{i\theta}a)\,d\theta,
 \qquad a\in\Sph^3.
\]
For every integer $m$ with $|m|\le5$,
\[
 \frac16\sum_{\zeta\in\mu_6}\zeta^m
 =\frac1{2\pi}\int_0^{2\pi}e^{im\theta}\,d\theta
 =\begin{cases}1,&m=0,\\0,&m\ne0.\end{cases}
\]
Expanding $P$ in monomials in $z,w,\overline z,\overline w$ gives
\[
 \frac16\sum_{\zeta\in\mu_6}P(\lambda\zeta a)=\overline P(a)
\]
for every $\lambda\in\Sph^1$. In particular, this average is independent
of $\lambda$.

For a monomial $z^{r_1}w^{r_2}\overline z^{s_1}\overline w^{s_2}$,
the fibre integral vanishes unless
\[
 r_1+r_2=s_1+s_2=r,\qquad 0\le r\le2.
\]
The surviving monomials are products of at most two entries of the
matrix $aa^*$, where $a=(z,w)^{\mathsf T}$. If $\pi(a)=(b,h)$, then
\[
 aa^*=\frac12\begin{pmatrix}1+h&b\\\overline b&1-h\end{pmatrix}.
\]
It follows that there is a polynomial $Q$ of degree at most $2$ on
$\R^3\simeq\C\times\R$ such that
\[
 \overline P(a)=Q(\pi(a)).
\]
Write $\sigma_j$ for normalized surface measure on $\Sph^j$. The Hopf
map sends $\sigma_3$ to $\sigma_2$: in the coordinates used above,
its height $2s-1$ is uniform on $[-1,1]$ and its longitude
$\alpha-\beta$ is uniform modulo $2\pi$. Invariance of $\sigma_3$ under
$a\mapsto e^{i\theta}a$ gives
\[
 \int_{\Sph^3}P\,d\sigma_3
 =\int_{\Sph^3}\overline P\,d\sigma_3
 =\int_{\Sph^2}Q\,d\sigma_2.
\]
The four points $q_j=\pi(a_j)$ are the vertices of a regular
tetrahedron. They satisfy
\[
 \frac14\sum_{j=0}^3q_j=0,\qquad
 \frac14\sum_{j=0}^3q_jq_j^{\mathsf T}=\frac13I_3.
\]
Thus they form a spherical $2$-design on $\Sph^2$. Combining the
preceding identities, we obtain
\begin{align*}
 \frac1{24}\sum_{j=0}^3\sum_{\zeta\in\mu_6}P(\lambda_j\zeta a_j)
 &=\frac14\sum_{j=0}^3\overline P(a_j)\\
 &=\frac14\sum_{j=0}^3Q(q_j)\\
 &=\int_{\Sph^2}Q\,d\sigma_2
 =\int_{\Sph^3}P\,d\sigma_3.
\end{align*}
This proves sufficiency.

Conversely, let $X$ be a $24$-point spherical $5$-design. By
\cref{thm:antipodal},
\[
 X=\{\pm u_1,\ldots,\pm u_{12}\}.
\]
The construction in \cref{sec:phase} and \cref{prop:phase-triangles}
give numbers $z_1,\ldots,z_{12}\in\Sph^1$ satisfying, for $i\ne j$,
\[
 (u_i\cdot u_j)^2=\frac{|z_i-z_j|^2}{12},
 \qquad
 \{z_1,\ldots,z_{12}\}
 =\bigsqcup_{j=1}^4\{\eta_j,\eta_j\omega,\eta_j\omega^2\},
\]
where the union counts multiplicities. By \cref{prop:triad}, there
exists a two-dimensional subspace $L\subset\R^4$ such that
\[
 |X\cap L\cap\Sph^3|\ge6.
\]
It follows from \cref{prop:circle} that there are $T\in O(4)$ and
$\lambda_0,\ldots,\lambda_3\in\Sph^1$ satisfying
\[
 T(X)=\mathcal X(\lambda_0,\lambda_1,\lambda_2,\lambda_3).
\]
Replacing $T$ by the orthogonal map $\overline{\lambda_0}T$, we get
\[
 (\overline{\lambda_0}T)(X)
 =\mathcal X(1,\overline{\lambda_0}\lambda_1,
                 \overline{\lambda_0}\lambda_2,
                 \overline{\lambda_0}\lambda_3),
\]
as required.
\end{proof}

\begin{remark}
The twelve lines $\R u_1,\ldots,\R u_{12}$ of a $24$-point spherical
$5$-design satisfy, for every $x\in\R^4$,
\[
 \frac1{12}\sum_{i=1}^{12}(u_i\cdot x)^4=\frac18|x|^4.
\]
This is the equal-norm real projective $(2,2)$-design condition in the
terminology of \cite{ElzenaarWaldron2025}.
\end{remark}

\begin{proof}[Proof of \cref{cor:no-universal}]
Suppose that $Y\subset\Sph^3$ is a universally optimal $24$-point
configuration. For $k=5,8$, define
\[
 f_k(t)=(1+t)^k.
\]
Both functions are absolutely monotonic on $[-1,1)$. Let $X_{24}$ be
the normalized $D_4$ root system defined in \cref{sec:degree-five}.
Universal optimality implies, for $k=5,8$,
\[
 E_{f_k}(Y)\le E_{f_k}(X_{24}).
\]

We first show that equality for $f_5$ forces the spherical $5$-design
condition. For a multi-index $\gamma=(\gamma_1,\ldots,\gamma_4)$ of
nonnegative integers, write $|\gamma|=\sum_{j=1}^4\gamma_j$,
$x^\gamma=\prod_{j=1}^4x_j^{\gamma_j}$, and
$\gamma!=\prod_{j=1}^4\gamma_j!$. Set
\[
 m_\gamma(Y)=\sum_{y\in Y}y^\gamma,\qquad
 \mu_\gamma=\int_{\Sph^3}x^\gamma\,d\sigma(x).
\]
The multinomial theorem gives
\[
 E_{f_5}(Y)+24\cdot2^5
 =\sum_{k=0}^5\binom5k\sum_{|\gamma|=k}
 \frac{k!}{\gamma!}m_\gamma(Y)^2.
\]
For each $k$, rotational invariance implies that the integral
$\int_{\Sph^3}(y\cdot x)^k\,d\sigma(x)$ is independent of
$y\in\Sph^3$. Consequently,
\begin{align*}
 \sum_{|\gamma|=k}\frac{k!}{\gamma!}m_\gamma(Y)\mu_\gamma
 &=\sum_{y\in Y}\int_{\Sph^3}(y\cdot x)^k\,d\sigma(x)\\
 &=24\sum_{|\gamma|=k}\frac{k!}{\gamma!}\mu_\gamma^2.
\end{align*}
Since $X_{24}$ is a spherical $5$-design,
$m_\gamma(X_{24})=24\mu_\gamma$ for $|\gamma|\le5$. Subtracting its
energy and using the last identity, we obtain
\begin{align*}
 E_{f_5}(Y)-E_{f_5}(X_{24})
 &=\sum_{k=1}^5\binom5k\sum_{|\gamma|=k}\frac{k!}{\gamma!}
 \bigl(m_\gamma(Y)-24\mu_\gamma\bigr)^2\\
 &\ge0.
\end{align*}
Universal optimality gives the reverse inequality. All coefficients
in the sum are positive, so equality implies, for every $|\gamma|\le5$,
\[
 \frac1{24}\sum_{y\in Y}y^\gamma
 =\int_{\Sph^3}x^\gamma\,d\sigma(x).
\]
Thus $Y$ is a spherical $5$-design, and by \cref{thm:classification},
there exist $T\in O(4)$ and $\lambda_1,\lambda_2,\lambda_3\in\Sph^1$
such that
\[
 T(Y)=\mathcal X(1,\lambda_1,\lambda_2,\lambda_3).
\]

By \cite[\S5]{CohnConwayElkiesKumar2007}, the $D_4$ configuration
uniquely minimizes the $f_8$-energy in this family up to orthogonal
equivalence. Therefore
\[
 E_{f_8}(X_{24})\le
 E_{f_8}\bigl(\mathcal X(1,\lambda_1,\lambda_2,\lambda_3)\bigr)
 =E_{f_8}(Y)\le E_{f_8}(X_{24}),
\]
so all three energies are equal and $Y$ is orthogonally equivalent
to $X_{24}$. On the other hand, \cite[Proposition~3.1]{CohnConwayElkiesKumar2007}
gives a $24$-point set $Z\subset\Sph^3$ for which
\[
 E_{f_8}(Z)<E_{f_8}(X_{24})=E_{f_8}(Y),
\]
contradicting universal optimality.
\end{proof}

\section*{Acknowledgements}
The authors thank Congpei An for helpful discussions and suggestions.
The authors acknowledge the use of AI tools. All mathematical arguments and proofs in the final manuscript were checked and written by the authors.

\end{document}